\documentclass[11pt]{article}
\usepackage[utf8]{inputenc}
\usepackage[T1]{fontenc}
\usepackage{amsmath,amssymb,amsthm}
\usepackage[margin=1.12in]{geometry}
\usepackage[hidelinks]{hyperref}
\hypersetup{pdftitle={Rigidity Results for Leray’s Self-Similar Solutions of the Navier–Stokes Equations in Morrey Spaces}, pdfauthor={Zhibing Zhang and Chunyi Zhao}}

\numberwithin{equation}{section}
\allowdisplaybreaks[2]
\newtheorem{theorem}{Theorem}[section]
\newtheorem{lemma}[theorem]{Lemma}
\newtheorem{proposition}[theorem]{Proposition}
\newtheorem{corollary}[theorem]{Corollary}
\theoremstyle{remark}
\newtheorem*{remark}{Remark}

\newcommand{\R}{\mathbb R}
\newcommand{\Morrey}{\dot{\mathcal M}}

\title{Rigidity Results for Leray’s Self-Similar Solutions of the Navier–Stokes Equations in Morrey Spaces}

\author{Zhibing Zhang\thanks{
  School of Mathematics and Statistics,
  Key Laboratory of Modeling,
  Simulation and Control of Complex Ecosystem in Dabie Mountains of Anhui Higher Education Institutes, Anqing Normal University, Anqing 246133, China (zhibingzhang29@126.com)}
  \enspace and\enspace Chunyi Zhao\thanks{
  School of Mathematical Sciences, Key Laboratory of MEA (Ministry of Education),
  Shanghai Key Laboratory of PMMP, East China Normal University, Shanghai 200241, China (cyzhao@math.ecnu.edu.cn)}}
\date{}

\begin{document}
\maketitle

\begin{abstract}
We establish Liouville theorems for backward self-similar profiles of the
three-dimensional Navier--Stokes equations in homogeneous Morrey spaces.
For outer exponents \(1<q\le3/2\), a weak profile in
\(\Morrey^{q,\ell}(\R^3)\) vanishes whenever \(1<\ell\le q\).
Divergence-free localization and interpolation on spheres yield sublinear
growth of the Dirichlet integral, including the critical case \(q=3/2\).
Together with the theorem of Chae and Wolf, this result yields vanishing
in \(L^{q,\infty}(\R^3)\) for every \(1<q<\infty\).
For \(3/2<q<\infty\), \(1\le\ell\le q\), we complete the Morrey range
by combining local energy and regularity estimates with localization at a fixed time.
At inner exponent \(\ell=1\), a local pressure estimate and a thin-annulus
iteration give vanishing for \(1<q\le3/2\) under
\(\liminf_{R\to\infty}R^{1-3/q}\log(2+E(R))=0\).
At the strong \(L^1\) endpoint, the corresponding condition is
\(\liminf_{R\to\infty}R^{-2}\log(2+E(R))<\infty\), where \(E(R)\)
is the Dirichlet integral on \(B_R\).
\end{abstract}



\section{Introduction}

Let \(T\in\R\) and \(a>0\). A backward self-similar solution centered at
\((0,T)\) has velocity and pressure of the form
\[
u(x,t)=\lambda(t)U(\lambda(t)x),\qquad
p(x,t)=\lambda(t)^2P(\lambda(t)x),\qquad
\lambda(t)=[2a(T-t)]^{-1/2},\quad t<T.
\]
With viscosity normalized to one, the profiles \(U\) and \(P\) satisfy
\begin{equation}\label{eq:leray}
-\Delta U+(U\cdot\nabla)U+a(y\cdot\nabla)U+aU+\nabla P=0,
\qquad \nabla\cdot U=0
\quad\text{in }\R^3.
\end{equation}
A weak solution of \eqref{eq:leray} means a pair consisting of
\(U\in W^{1,2}_{\rm loc}(\R^3;\R^3)\) and
\(P\in\mathcal D'(\R^3)\) satisfying both equations in distributions,
with the convection term understood as \(\operatorname{div}(U\otimes U)\).
The pressure is determined up to an additive constant.
Leray introduced this ansatz in his study of the Navier--Stokes equations
\cite{Leray}. Ne\v{c}as, R\r{u}\v{z}i\v{c}ka, and \v{S}ver\'ak proved
that every \(L^3(\R^3)\) profile vanishes \cite{NRS}. Tsai extended this
conclusion to \(L^p(\R^3)\) for \(3<p<\infty\), proved that bounded
profiles are constant, and obtained a vanishing criterion in terms of the
local energy of the time-dependent solution \cite{Tsai}. Chae and Wolf
proved vanishing in \(L^{q,\infty}(\R^3)\) for \(3/2<q<\infty\)
\cite{ChaeWolf}. Guevara and Phuc obtained further criteria in
Marcinkiewicz and Morrey spaces \cite{GuevaraPhuc}.

We use \(q\) for the outer Morrey exponent and \(\ell\) for the exponent
of integration on each ball. For \(1\le\ell\le q<\infty\), the norm is
\begin{equation}\label{eq:morrey}
\|f\|_{\Morrey^{q,\ell}(\R^3)}
=\sup_{x\in\R^3,\,R>0}
R^{3/q-3/\ell}\|f\|_{L^\ell(B_R(x))}.
\end{equation}
Wang, Jiu, and Wei proved vanishing for \(2<\ell\le q<\infty\) and,
at inner exponent \(\ell=1\), for \(3/2<q<6\)
\cite[Theorems~1.1 and~1.2]{WangJiuWei}. Since
\(\Morrey^{q,\ell}(\R^3)\hookrightarrow\Morrey^{q,1}(\R^3)\) by H\"older's
inequality on balls, their second theorem covers every \(1\le\ell\le q\)
in this intermediate range. The principal new range in
Theorem~\ref{thm:main} is \(1<q\le3/2\) with \(1<\ell\le q\).
The theorem also covers \(1\le\ell\le2\) for every \(6\le q<\infty\),
completing the large-exponent range. Theorem~\ref{thm:inner} treats
\(\ell=1\), \(1\le q\le3/2\), under growth conditions on the Dirichlet
integral. In particular, \(\Morrey^{1,1}(\R^3)=L^1(\R^3)\) with equal norms.

Write \(B_R=B_R(0)\) and denote the Dirichlet integral by
\begin{equation}\label{eq:energy}
E(R)=\int_{B_R}|\nabla U|^2\,dy.
\end{equation}

\begin{theorem}\label{thm:main}
Let \(a>0\), and let \(U\in W^{1,2}_{\mathrm{loc}}(\R^3)\) be a weak
solution of \eqref{eq:leray} with pressure \(P\).
Suppose that \(U\in\Morrey^{q,\ell}(\R^3)\) and that the exponents
lie in one of the two ranges below.
\[
\begin{alignedat}{3}
\mathrm{(i)}  &\quad 1<q\le 3/2,    &\qquad& 1<\ell\le q,\\
\mathrm{(ii)} &\quad 3/2<q<\infty,  && 1\le\ell\le q.
\end{alignedat}
\]
Then \(U\equiv0\) and \(P\) is constant.
\end{theorem}

\begin{theorem}\label{thm:inner}
Let \(a>0\), and let \(U\in W^{1,2}_{\mathrm{loc}}(\R^3)\) be a weak
solution of \eqref{eq:leray} with pressure \(P\).
Suppose that either of the following conditions holds:
\begin{align}
&\mathrm{(i)}\quad U\in\Morrey^{q,1}(\R^3),\quad 1<q\le3/2,
\qquad
\liminf_{R\to\infty}\frac{\log(2+E(R))}{R^{3/q-1}}=0;
\label{eq:inner-growth}\\
&\mathrm{(ii)}\quad U\in L^1(\R^3),\qquad
\liminf_{R\to\infty}\frac{\log(2+E(R))}{R^2}<\infty.
\label{eq:lone-growth}
\end{align}
Then \(U\equiv0\) and \(P\) is constant.
\end{theorem}

\begin{corollary}\label{cor:weak-Lq}
Let \(a>0\), and let \(U\in W^{1,2}_{\mathrm{loc}}(\R^3)\) be a weak
solution of \eqref{eq:leray} with pressure \(P\). If
\(U\in L^{q,\infty}(\R^3)\) for some \(1<q<\infty\), then
\(U\equiv0\) and \(P\) is constant.
\end{corollary}

\begin{proof}
Fix \(1<\ell<q\) and put \(K=\|U\|_{L^{q,\infty}}\), with the
weak Lebesgue quasi-norm defined by the distribution function. On any ball
\(B\),
\begin{align*}
\int_B |U|^\ell
&=\ell\int_0^\infty t^{\ell-1}
          \bigl|\{x\in B:|U(x)|>t\}\bigr|\,dt\\
&\le \ell\int_0^\infty t^{\ell-1}
          \min\{|B|,K^qt^{-q}\}\,dt
=\frac{q}{q-\ell}K^\ell |B|^{1-\ell/q}.
\end{align*}
Hence \(U\in\Morrey^{q,\ell}(\R^3)\) by \eqref{eq:morrey}, and
Theorem~\ref{thm:main} applies.
\end{proof}

\begin{remark}
For \(1<q\le3/2\), the proof of Theorem~\ref{thm:inner} in fact gives
an absolute constant \(c_*>0\) such that
\begin{equation}\label{eq:exp}
U\not\equiv0\quad\Longrightarrow\quad
\liminf_{R\to\infty}\frac{\log(2+E(R))}{R^{3/q-1}}
\ge\frac{c_*}{\|U\|_{\Morrey^{q,1}(\R^3)}},
\end{equation}
whenever \(U\in\Morrey^{q,1}(\R^3)\). At \(q=1\), any nonzero
\(L^1\) profile would satisfy
\begin{equation}\label{eq:lone-necessary}
\lim_{R\to\infty}\frac{\log(2+E(R))}{R^2}=+\infty.
\end{equation}
It remains open whether the growth assumptions in
Theorem~\ref{thm:inner} can be removed. No optimality of the exponent
\(3/q-1\) is asserted.
\end{remark}

The two extensions address different obstructions in the estimates of
Wang, Jiu, and Wei. For \(q>3/2\), their cubic estimate uses the embedding
\(\Morrey^{q,1}(\R^3)\hookrightarrow\dot B_{\infty,\infty}^{-3/q}(\R^3)\) and the
refined Sobolev inequality of Meyer, G\'erard, and Oru \cite{MGO}.
The resulting power of the Dirichlet integral is \(9/(2q+6)\), which
tends to one as \(q\downarrow3/2\). For \(1<q<3/2\), the exponent
\(2+2q/3\) is below three, so the local \(L^{2+2q/3}\) estimate no
longer controls the cubic term directly by H\"older's inequality.
We choose
\(1<p<\min\{\ell,6/5\}\) and estimate the cubic flux on spheres where
the \(L^p\) norm and the angular Dirichlet integral are both controlled.
Two-dimensional interpolation gives the energy exponent \((3-p)/2<1\).
For \(1<q<3/2\), a tangential right inverse of the surface divergence
\cite[Lemma~12.1]{Tao} corrects the divergence of the cutoff field.
At \(q=3/2\), a Bogovski\u{\i} correction on the ball and a local
\(L^3\) estimate control the correction term with exponent
\((7-p)/6<1\). In both cases iteration gives \(E(R)=O(R^\delta)\) for
some \(\delta<1\), which implies the local vorticity criterion of Chae
and Wolf \cite[Theorem~1.1]{ChaeWolf}.

For \(q\ge6\), integrating the rescaled global Morrey bound up to \(T\)
gives a divergent time integral, already logarithmic at \(q=6\).
We instead choose a time \(t_0<T\) at which \(u(\cdot,t_0)=U\).
On cylinders ending at \(t_0\), rescaling by a radius \(r\) bounds the
Morrey norm of the rescaled velocity on \(B_4\) by \(r^{1-3/q}\|U\|_{\Morrey^{q,1}(\R^3)}\), uniformly in
the spatial center. Applying the Caccioppoli estimate of Wang, Jiu, and Wei
\cite[Proposition~4.1]{WangJiuWei}, we can choose a single radius \(r\),
independent of the center, for which Kwon's smallness condition
\cite[Theorem~1.3]{Kwon} holds. This yields a global bound for
\(U\), to which Tsai's bounded-profile theorem applies \cite{Tsai}.
For \(\ell>3/2\), the same scaling also gives the small local
\(L^\infty_tL^s_x\) bound required by the regularity criterion of Chae
and Wolf \cite{ChaeWolf}, with \(3/2<s\le\min\{\ell,3\}\). The
Morrey-space Caccioppoli estimate reaches \(1\le\ell\le3/2\), including
the endpoint \(\ell=1\).

At \(\ell=1\), \(1\le q\le3/2\), we avoid the endpoint estimate for the
surface inverse of divergence by using a local pressure decomposition.
On an annulus of width \(h\) and velocity mass \(m\), the terms linear
in the Dirichlet integral carry the coefficient \(Cm/h^2\). For \(q>1\),
the Morrey bound permits at least \(cR^{3/q-1}/M\) absorbing steps between
\(R\) and \(2R\), where \(M=\|U\|_{\Morrey^{q,1}(\R^3)}\). At \(q=1\), the
vanishing \(L^1\) mass of distant annuli permits arbitrarily large fixed
multiples of \(R^2\) absorbing steps. This yields a polynomial bound on
the Dirichlet integral under the respective growth hypotheses. A single
coarse-scale estimate then gives \(E(R)=O(R^{3-3/q})\) throughout
\(1\le q\le3/2\). For \(q<3/2\) we apply the sublinear-energy criterion;
at \(q=3/2\), pressure reconstruction gives finite local energy in the
time-dependent variables, so Tsai's local-energy theorem yields vanishing
\cite{Tsai}.

Section~\ref{sec:prelim} gives the interpolation and iteration estimates
used below. Sections~\ref{sec:local} and~\ref{sec:growth} establish the
Dirichlet integral bound for part~\textup{(i)} of Theorem~\ref{thm:main}.
Section~\ref{sec:upper} proves part~\textup{(ii)}.
Section~\ref{sec:inner} proves Theorem~\ref{thm:inner}.

\section{Local interpolation and Liouville criteria}\label{sec:prelim}

Unless indicated otherwise, constants may depend on the exponents, on
\(a\), and on the assumed Morrey and energy bounds, but are independent
of the radii.

Every weak profile in Theorem~\ref{thm:main} or Theorem~\ref{thm:inner}
is smooth. Indeed, \(U\in L^6_{\rm loc}\) and \(\nabla U\in L^2_{\rm loc}\)
imply \((U\cdot\nabla)U\in L^{3/2}_{\rm loc}\). The drift belongs to
\(L^2_{\rm loc}\), so interior Stokes estimates give
\(U\in W^{2,3/2}_{\rm loc}\), \(P\in W^{1,3/2}_{\rm loc}\) modulo
constants, and then \(\nabla U\in L^3_{\rm loc}\).
The convection term now belongs to \(L^2_{\rm loc}\). A second Stokes
estimate gives \(U\in W^{2,2}_{\rm loc}\subset L^\infty_{\rm loc}\),
and the usual interior bootstrap yields smoothness. The associated
time-dependent solution is therefore smooth for \(t<T\).

\begin{lemma}[Local Morrey--Sobolev estimate]\label{lem:ms}
Let \(1\le q<\infty\), \(U\in W^{1,2}_{\rm loc}(\R^3)\cap\Morrey^{q,1}(\R^3)\),
and set \(M=\|U\|_{\Morrey^{q,1}}\), \(\nu=2+2q/3\).
Then for every \(L>0\),
\begin{equation}\label{eq:ms}
\int_{B_L}|U|^\nu
\le C_q\bigl(M^{\nu-2}E(L)+M^\nu L^{1-6/q}\bigr).
\end{equation}
\end{lemma}

\begin{proof}
Assume \(M>0\), and let \(\mathcal M_{\rm HL}\) be the Hardy--Littlewood
maximal operator. For a Lebesgue point \(x\in B_L\) of \(U\) and
\(0<h\le L\), set
\[
X(x)=\mathcal M_{\rm HL}(\mathbf1_{B_L}|\nabla U|)(x),
\qquad
D=B_h(x)\cap B_L,\qquad U_D=|D|^{-1}\int_D U.
\]
The ball of radius \(h/2\) centered at \((1-h/(2L))x\) is contained
in \(D\), so \(|D|\ge c h^3\). For smooth \(U\), integrate along the
segments from \(x\) to \(y\in D\). Approximation in \(W^{1,2}(B_L)\)
gives the same estimate for Sobolev fields at almost every \(x\in B_L\). Thus
\begin{align*}
|U(x)-U_D|
&\le \frac{1}{|D|}\int_D |x-y|
           \int_0^1|\nabla U(x+t(y-x))|\,dt\,dy\\
&\le \frac h{|D|}
   \int_0^1 t^{-3}
   \int_{x+t(D-x)}|\nabla U(z)|\,dz\,dt\\
&\le \frac h{|D|}\int_0^1 t^{-3}
   \int_{B_{th}(x)\cap B_L}|\nabla U(z)|\,dz\,dt
\le ChX(x),\\
|U_D|
&\le \frac1{|D|}\int_{B_h(x)}|U|
\le CMh^{-3/q}.
\end{align*}
With \(h_*=(M/X(x))^{q/(q+3)}\) when \(X(x)>0\) and \(h_*=\infty\)
otherwise, take \(h=\min\{h_*,L\}\). Then
\[
 hX(x)+Mh^{-3/q}
 \le
 \begin{cases}
  2M^{q/(q+3)}X(x)^{3/(q+3)},& h_*\le L,\\
  2ML^{-3/q},& h_*>L.
 \end{cases}
\]
Since \(3\nu/(q+3)=2\) and \(q\nu/(q+3)=\nu-2\), the \(L^2\)
bound for the maximal operator yields
\begin{align*}
\int_{B_L}|U|^\nu
&\le C_q M^{\nu-2}\int_{B_L}X^2
       +C_qM^\nu L^{3-3\nu/q}\\
&\le C_q M^{\nu-2}\int_{B_L}|\nabla U|^2
       +C_qM^\nu L^{1-6/q}.
\end{align*}
\end{proof}

For a weak profile \(U\in\Morrey^{q,1}\) with \(1\le q<\infty\),
sublinear growth of \(E\) is sufficient for the vorticity criterion
of Chae and Wolf. Specifically, if \(E(R)=O(R^\delta)\) with
\(\delta<1\), then \(B_1(y)\subset B_{1+|y|}\) gives
\begin{align*}
\|U\|_{L^1(B_1(y))}&\le \|U\|_{\Morrey^{q,1}},\\
\|\nabla\times U\|_{L^2(B_1(y))}^2
&\le C\int_{B_{1+|y|}}|\nabla U|^2
\le C(1+|y|)^\delta.
\end{align*}
In particular,
\begin{equation}\label{eq:cwcriteria}
\|U\|_{L^1(B_1(y))}
+\|\nabla\times U\|_{L^2(B_1(y))}
=o(|y|^{1/2})\qquad (|y|\to\infty).
\end{equation}
By \cite[Theorem~1.1]{ChaeWolf}, the profile is a constant vector \(U_0\).
For every \(R>0\),
\[
 |B_1|\,|U_0| R^{3/q}
 = R^{3/q-3}\int_{B_R}|U_0|
 \le \|U\|_{\Morrey^{q,1}} .
\]
Letting \(R\to\infty\) gives \(U_0=0\).

\begin{lemma}[Iteration on a fixed interval]\label{lem:iterate}
Suppose \(e\) is nonnegative and bounded on \([1,2]\). Assume that
for some \(\beta\in(0,1)\) and \(N>0\), and for every \(\varepsilon\in(0,1)\),
\[
e(r)\le \varepsilon e(s)
 +C_\varepsilon(s-r)^{-N}\bigl(1+e(s)^\beta\bigr),
\qquad 1\le r<s\le2.
\]
Then \(e(1)\le C\), where \(C\) depends only on \(\beta\), \(N\)
and the constants \(C_\varepsilon\).
\end{lemma}

\begin{proof}
Put \(d=s-r\) and \(\gamma=N/(1-\beta)\).
For \(0<\vartheta<1\), use \(\varepsilon=\vartheta/2\) in the
hypothesis and Young's inequality in the form
\[
C_\varepsilon d^{-N}e(s)^\beta
\le \tfrac{\vartheta}{2}e(s)
   +C_{\vartheta,\beta}
                \bigl(C_\varepsilon d^{-N}\bigr)^{1/(1-\beta)}.
\]
Since \(d\le1\),
\(
e(r)\le\vartheta e(s)+C_\vartheta d^{-\gamma}.
\)
Take \(r_j=2-2^{-j}\) and \(\vartheta<2^{-\gamma}\). Then
\begin{align*}
e(1)
&\le \vartheta^n e(r_n)
    +C_\vartheta\sum_{j=0}^{n-1}
       \vartheta^j(r_{j+1}-r_j)^{-\gamma}\\
&\le \vartheta^n\sup_{[1,2]}e
    +2^\gamma C_\vartheta\sum_{j=0}^{n-1}(\vartheta2^\gamma)^j.
\end{align*}
The first term tends to zero by boundedness of \(e\), and the geometric
series converges because \(\vartheta 2^\gamma<1\).
\end{proof}

\section{Pressure-free local estimates}\label{sec:local}

We localize the energy identity with a radial cutoff \(\phi\) and use two
constructions to correct the divergence of \(\phi v\). The first uses the Bogovski\u{\i}
operator on a ball. The second uses a tangential vector field on each
sphere, following the construction in \cite[Lemma~12.1]{Tao}.

Suppose \((v,\pi)\) is smooth in a neighborhood of \(\overline{B_2}\)
and satisfies the rescaled system
\begin{equation}\label{eq:scaled}
 -\Delta v+(v\cdot\nabla)v+b(x\cdot\nabla v+v)+\nabla\pi=0,
 \qquad \operatorname{div}v=0,\qquad b\ge0 .
\end{equation}
For \(1\le r<s\le2\), write
\[
 d=s-r,\qquad F(z)=\int_{B_z}|\nabla v|^2,\qquad F=F(s),\qquad
 A=\|v\|_{L^p(B_s)},\qquad W=\|v\|_{L^2(B_s)} .
\]
If \(AF=0\), then \(F(r)=0\), so we may assume \(A,F>0\).
The constants in this section are independent of \(v,\pi,b,r,s\).
Integrals without an indicated domain are over \(B_s\), and
\(\|\cdot\|_{k,S}=\|\cdot\|_{L^k(\mathbb S^2)}\).
The two-dimensional Gagliardo--Nirenberg inequality in local charts gives
\begin{equation}\label{eq:spherical-gn}
 \|f\|_{k,S}
 \le C_{p,k}\|f\|_{p,S}^{p/k}
       \bigl(\|\nabla_{\mathbb S^2}f\|_{2,S}+\|f\|_{p,S}\bigr)^{1-p/k},
 \qquad 1\le p<k<\infty .
\end{equation}
Angular derivatives of ambient vector fields act componentwise.

Let \(\phi\) be a Lipschitz cutoff with \(0\le\phi\le1\),
\(\phi=1\) on \(B_r\), and \(\phi=0\) on \(\partial B_s\).
We choose a zero-trace correction \(w\) to make \(\psi=\phi v-w\)
divergence free. Then
\[
 \operatorname{div}w=v\cdot\nabla\phi,\qquad
 \psi=\phi v-w,\qquad
 \operatorname{div}\psi=0,\qquad
 \int\nabla\pi\cdot\psi=0 .
\]
Testing \eqref{eq:scaled} with \(\psi\) and integrating by parts gives
\begin{align}
 F(r)&\le\int\phi|\nabla v|^2
 =-V_\phi+V_w-C_\phi+C_w-bD_\phi+bD_w,\label{eq:local-energy-test}\\
 V_\phi&=\int\nabla v:(v\otimes\nabla\phi),&
 V_w&=\int\nabla v:\nabla w,\notag\\
 C_\phi&=\int(v\cdot\nabla)v\cdot\phi v
       =-\tfrac12\int |v|^2(v\cdot\nabla\phi),\label{eq:local-convection-test}\\
 C_w&=\int(v\cdot\nabla)v\cdot w
     =-\int(v\cdot\nabla)w\cdot v,\notag\\
 D_\phi&=\int(x\cdot\nabla v+v)\cdot\phi v
        =-\tfrac12\int(\phi+x\cdot\nabla\phi)|v|^2,\label{eq:drift-v}\\
 D_w&=\int(x\cdot\nabla v+v)\cdot w
      =-\int v\cdot(2w+x\cdot\nabla w).\label{eq:drift-w}
\end{align}

\begin{lemma}[Mixed volume--surface estimate]\label{lem:mixed}
Let \(1<p<3/2\). For each \(0<\varepsilon<1\), there are
\(C_\varepsilon>0\) and \(N=N(p)>0\) such that
\begin{equation}\label{eq:mixed}
\begin{split}
 F(r)\le {}&\varepsilon F+C_\varepsilon d^{-N}
 \bigl[(1+b)W^2+A^pF^{(3-p)/2}+A^3\\
 &\hspace{23mm}+\|v\|_{L^3(B_s)}^2
                \bigl(A^{p/3}F^{(3-p)/6}+A\bigr)\bigr] .
\end{split}
\end{equation}
\end{lemma}

\begin{proof}
For each radius \(t\in[r,s]\), write \(v(t)\) for the angular
function \(\omega\mapsto v(t\omega)\). Set
\[
 f_0(t)=\|v(t)\|_{p,S}^p,\qquad
 g_0(t)=\|\nabla_{\mathbb S^2}v(t)\|_{2,S}^2,\qquad
 \int_r^s f_0\le A^p,\qquad \int_r^s g_0\le F .
\]
Define the set of radii
\[
 G=\{t\in(r,s):f_0(t)\le4A^p/d,\ g_0(t)\le4F/d\}.
\]
Chebyshev's inequality gives \(|(r,s)\setminus G|\le d/2\).
To concentrate the radial derivative on \(G\), set
\[
 \phi(t)=1-\frac{|G\cap(r,t)|}{|G|}\quad(r\le t\le s),\qquad
 D=\{t\omega:t\in G,\ \omega\in\mathbb S^2\}.
\]
Extend \(\phi\) by \(1\) for \(t\le r\) and \(0\) for \(t\ge s\), so
\[
 \phi'=-\frac{\mathbf1_G}{|G|},\qquad
 |\nabla\phi|\le 2d^{-1}\mathbf1_D.
\]
By \eqref{eq:spherical-gn} with \(k=3\),
\begin{align}
 \|v\|_{L^3(D)}^3
 &\le C\int_G f_0(t)
      \bigl(g_0(t)^{(3-p)/2}+f_0(t)^{(3-p)/p}\bigr)\,dt\notag\\
 &\le C d\,\frac{A^p}{d}
      \left[\left(\frac{F}{d}\right)^{(3-p)/2}
          +\left(\frac{A^p}{d}\right)^{(3-p)/p}\right]\notag\\
 &=C\bigl(d^{-(3-p)/2}A^pF^{(3-p)/2}+d^{1-3/p}A^3\bigr).
 \label{eq:good-shell-cubic}
\end{align}
Since \(v\cdot\nabla\phi\) has mean zero, we can correct it with the
Bogovski\u{\i} operator \(\mathcal B_s\) on \(B_s\)
\cite[Chapter~III]{Galdi}. Specifically,
\[
 \int(v\cdot\nabla\phi)=\int\operatorname{div}(\phi v)=0,\qquad
 w=\mathcal B_s(v\cdot\nabla\phi).
\]
Then \(w\) has zero trace, and
\begin{align*}
 \|\nabla w\|_{L^k(B_s)}
 &\le C\|v\cdot\nabla\phi\|_{L^k(B_s)}
 \le C d^{-1}\|v\|_{L^k(D)} \qquad(k=2,3),\\
 \|w\|_{L^2(B_s)}&\le C\|\nabla w\|_{L^2(B_s)}\le C d^{-1}W .
\end{align*}
The terms in \eqref{eq:local-energy-test} satisfy
\begin{align*}
 |V_\phi|+|V_w|
 &\le F^{1/2}
   \bigl(\|v\otimes\nabla\phi\|_{L^2(B_s)}+\|\nabla w\|_{L^2(B_s)}\bigr)\\
 &\le C d^{-1} F^{1/2}W\le\varepsilon F+C_\varepsilon d^{-2}W^2,\\
 |C_\phi|&\le C d^{-1}\|v\|_{L^3(D)}^3,\\
 |C_w|&\le\|v\|_{L^3(B_s)}^2\|\nabla w\|_{L^3(B_s)}
       \le C d^{-1}\|v\|_{L^3(B_s)}^2\|v\|_{L^3(D)},\\
 |D_\phi|+|D_w|
 &\le C(1+d^{-1})W^2
     +W\bigl(2\|w\|_{L^2(B_s)}+s\|\nabla w\|_{L^2(B_s)}\bigr)
 \le C d^{-1}W^2 .
\end{align*}
Substituting \eqref{eq:good-shell-cubic} in the two convection bounds
and combining the estimates in \eqref{eq:local-energy-test} proves
\eqref{eq:mixed}.
\end{proof}

\begin{lemma}[Tangential correction estimate]\label{lem:tangential}
Let \(1<p<6/5\). For each \(0<\varepsilon<1\), there are
\(C_\varepsilon>0\) and \(N=N(p)>0\) such that
\begin{equation}\label{eq:tangential}
\begin{split}
 F(r)\le {}&\varepsilon F+C_\varepsilon d^{-N}
 \bigl[(1+b)W^2+A^2+A^p F^{(2-p)/2}\\
 &\hspace{22mm}+A^pF^{(3-p)/2}+A^2F^{1/2}+A^3
                      +b(AF^{1/2}+A^2)\bigr] .
\end{split}
\end{equation}
\end{lemma}

\begin{proof}
\emph{Spherical inverse of divergence.}
For \(x=t\omega\), write \(v(t\omega)=v_n(t,\omega)\omega+v_\tau(t,\omega)\).
Then
\begin{align*}
 \partial_t(t^2v_n)+t\operatorname{div}_{\mathbb S^2}v_\tau&=0,\\
 \int_{\mathbb S^2}v_n(t)\,d\omega
 &=t^{-2}\int_{B_t}\operatorname{div}v=0 .
\end{align*}
The flux identity allows us to invert
\(\Delta_{\mathbb S^2}=\operatorname{div}_{\mathbb S^2}\nabla_{\mathbb S^2}\)
on mean-zero functions. With
\[
 \mathcal T=\nabla_{\mathbb S^2}\Delta_{\mathbb S^2}^{-1},\qquad
 H=\mathcal T v_n,
\]
one has
\[
 \operatorname{div}_{\mathbb S^2}H=v_n,\qquad
 \partial_tH=-2t^{-1}H-t^{-1}\mathcal T\operatorname{div}_{\mathbb S^2}v_\tau .
\]
Spherical elliptic estimates give
\begin{equation}\label{eq:tangential-elliptic}
 \|H(t)\|_{W^{1,k}(\mathbb S^2)}+\|\partial_tH(t)\|_{k,S}
 \le C_k\bigl(\|v_n(t)\|_{k,S}+\|v_\tau(t)\|_{k,S}\bigr)
 \le C_k\|v(t)\|_{k,S},\qquad 1<k<\infty .
\end{equation}
In particular,
\begin{equation}\label{eq:tangential-embeddings}
 \|H(t)\|_{2,S}\le C_p\|H(t)\|_{W^{1,p}(\mathbb S^2)}
                 \le C_p\|v(t)\|_{p,S},\qquad
 \|H(t)\|_{4,S}\le C\|v(t)\|_{4/3,S}.
\end{equation}
For a smooth radial cutoff \(\phi\), define
\(w(t,\omega)=t\phi'(t)H(t,\omega)\). This tangential field satisfies
\[
 \operatorname{div}w=t^{-1}\operatorname{div}_{\mathbb S^2}w
 =\phi'v_n=v\cdot\nabla\phi .
\]

\emph{Choice of cutoff.}
Let
\[
 f_0(t)=\|v(t)\|_{p,S}^p,\qquad
 g(t)=\|\partial_t v(t)\|_{2,S}^2+\|\nabla_{\mathbb S^2}v(t)\|_{2,S}^2,
 \qquad \int_r^s f_0\le C A^p,\quad \int_r^s g\le CF .
\]
Let \(\mathcal M_{\mathbb R}\) be the centered maximal operator on
\(\mathbb R\), applied to \(g\) extended by zero. Chebyshev's inequality
and the weak \(L^1\) estimate, for a sufficiently large fixed \(K_0\), give
\begin{align*}
 \bigl|\{t:f_0(t)>K_0 A^p/d\}\bigr|
 +\bigl|\{t:\mathcal M_{\mathbb R}g(t)>K_0 F/d\}\bigr|
 &\le C d/K_0\le d/4 ,
\end{align*}
where the first set is taken in \((r,s)\).
The middle half of \((r,s)\) therefore contains a compact set of radii
\[
 G\subset (r+d/4,s-d/4)
 \cap\{f_0\le K_0A^p/d,\ \mathcal M_{\mathbb R}g\le K_0F/d\},
 \qquad |G|\ge d/8 .
\]
For \(t\in G\), \(\tau\in[r,s]\), let \(I(t,\tau)\) be the interval between them.
Writing \(L=Ad^{-1/p}\) and \(K=(F/d)^{1/2}\), we obtain
\begin{align*}
 \int_{I(t,\tau)}g&\le C|\tau-t|F/d,\\
 \|v(\tau)-v(t)\|_{p,S}
 &\le C\int_{I(t,\tau)}\|\partial_\xi v(\xi)\|_{2,S}\,d\xi
 \le C|\tau-t|^{1/2}\left(\int_{I(t,\tau)}g\right)^{1/2}
 \le C|\tau-t|K .
\end{align*}
Thus
\begin{equation}\label{eq:tangential-nearby}
 \|v(\tau)\|_{p,S}\le C(L+|\tau-t|K),\qquad t\in G .
\end{equation}
Fix a nonnegative smooth mollifier \(\varrho\) supported in
\([-1,1]\) with integral one, and put
\(\varrho_h(t)=h^{-1}\varrho(t/h)\).
For \(0<\eta<1\), set
\[
 h=\min\{d/8,L/(\eta\sqrt{dF})\},\qquad
 \phi(\tau)=1-\frac{1}{|G|}\int_r^\tau
               (\varrho_h*\mathbf1_G)(\xi)\,d\xi,\qquad r\le\tau\le s.
\]
Extend \(\phi\) by \(1\) for \(\tau\le r\) and \(0\) for \(\tau\ge s\).
With \(G_h=\{\operatorname{dist}(\tau,G)\le h\}\), the cutoff satisfies
\[
 \operatorname{supp}\phi'\cup\operatorname{supp}\phi''\subset G_h\subset(r,s),
 \qquad \|\phi'\|_\infty\le C/d,\qquad
 \|\phi''\|_\infty\le C/(dh).
\]
In \eqref{eq:tangential-nearby}, choose \(t\in G\) with \(|\tau-t|\le h\)
when \(\tau\in G_h\). This gives
\[
 hK\le L/(\eta d),\qquad
 V(\tau):=\|v(\tau)\|_{p,S}\le C(L+hK)\le C_\eta d^{-1}L=:L_* .
\]
Since \(\phi'\) vanishes near both boundary spheres, \(w\) extends
smoothly by zero outside the annulus.

\emph{Viscosity.}
Differentiation, with angular derivatives taken componentwise in
\(\R^3\), gives
\begin{align*}
 \partial_t w&=(\phi'+t\phi'')H+t\phi'\partial_t H,\qquad
 \nabla_{\mathbb S^2}w=t\phi'\nabla_{\mathbb S^2}H,\\
 \|\nabla w\|_{L^2(B_s)}
 &\le C\bigl(\|\phi'v\|_{L^2(B_s)}+\|\phi''H\|_{L^2(B_s)}\bigr).
\end{align*}
Here the last bound follows from \eqref{eq:tangential-elliptic}
and \(1\le t\le2\).
For \(\tau\in G_h\), take a closest \(t\in G\); then \(I(t,\tau)\subset G_h\).
By \eqref{eq:spherical-gn} with \(k=2\),
\[
 \|v(\xi)\|_{2,S}
 \le C\bigl(L_*^{p/2}g(\xi)^{(2-p)/4}+L_*\bigr),\qquad \xi\in G_h .
\]
Using \(I=I(t,\tau)\), \eqref{eq:tangential-elliptic}, and
\eqref{eq:tangential-embeddings}, we obtain
\begin{align*}
 \|H(\tau)\|_{2,S}
 &\le C L+C\int_I\|v(\xi)\|_{2,S}\,d\xi\\
 &\le C L+C |I|
    \bigl(L_*^{p/2}(F/d)^{(2-p)/4}+L_*\bigr)\\
 &\le C L+C h\bigl(L_*^{p/2}(F/d)^{(2-p)/4}+L_*\bigr).
\end{align*}
Here \(\int_I g^\gamma\le |I|^{1-\gamma}(\int_Ig)^\gamma
\le C|I|(F/d)^\gamma\) for \(0<\gamma<1\).
The corresponding volume estimates are
\begin{align*}
 \|\phi''H\|_{L^2(B_s)}
 &\le \frac{C L}{\sqrt d\,h}
       +C d^{-1/2}\bigl(L_*^{p/2}(F/d)^{(2-p)/4}+L_*\bigr),\\
 \|\phi' v\|_{L^2(B_s)}
 &\le \frac C d
   \left(L_*^{p/2}
        \left(\int_{G_h}g^{(2-p)/2}\right)^{1/2}+L_*d^{1/2}\right)\\
 &\le C d^{-1/2}\bigl(L_*^{p/2}(F/d)^{(2-p)/4}+L_*\bigr),\\
 \frac{L}{\sqrt d\,h}
 &=\max\{8Ld^{-3/2},\eta F^{1/2}\}
 \le 8Ld^{-3/2}+\eta F^{1/2}.
\end{align*}
After increasing \(N=N(p)\) if necessary, we obtain
\begin{align}
 \|\nabla w\|_{L^2(B_s)}
 &\le C\eta F^{1/2}
   + C_\eta d^{-N}\bigl(A+A^{p/2}F^{(2-p)/4}\bigr),\notag\\
 \|w\|_{L^2(B_s)}
 &\le C d^{-1}\left(\int_{G_h}\|H(t)\|_{2,S}^2\,dt\right)^{1/2}
 \le C d^{-1/2} L_*\le C_\eta d^{-N}A .\label{eq:tangent-w-l2}
\end{align}
Choosing \(\eta\) sufficiently small in terms of \(\varepsilon\)
and applying Young's inequality gives
\begin{align*}
 |V_w|&\le F^{1/2}\|\nabla w\|_{L^2(B_s)}
 \le \tfrac{\varepsilon}{2}F+
   C_\varepsilon d^{-N}\bigl(A^2+A^p F^{(2-p)/2}\bigr),\\
 |V_\phi|&\le C d^{-1}W F^{1/2}
 \le \tfrac{\varepsilon}{2}F+C_\varepsilon d^{-2}W^2 .
\end{align*}

\emph{Convection.}
From \eqref{eq:local-convection-test},
\[
 C_\phi=-\tfrac12\int_r^s t^2\phi'(t)
               \int_{\mathbb S^2}|v|^2v_n\,d\omega\,dt,\qquad
 -C_w=J_1+J_2 ,
\]
where \((v\cdot\nabla)=v_n\partial_t+t^{-1}v_\tau\cdot\nabla_{\mathbb S^2}\)
acts componentwise on ambient vector fields and gives
\begin{align*}
 J_1&=\int_r^s t^2\phi'(t)\int_{\mathbb S^2}
       \bigl(v_n(H+t\partial_tH)
             +(v_\tau\cdot\nabla_{\mathbb S^2})H\bigr)\cdot v\,d\omega\,dt,\\
 J_2&=\int_r^s t^3\phi''(t)Q(t)\,dt,\qquad
 Q(t)=\int_{\mathbb S^2}v_n(v_\tau\cdot H)\,d\omega .
\end{align*}
To remove \(\phi''\) from the convection term, integrate \(J_2\) by
parts in the radial variable. The boundary terms vanish since
\(\phi'\) has compact support in \((r,s)\). Thus
\begin{align*}
 J_2&=-\int_r^s\phi'(t)\bigl(3t^2Q(t)+t^3Q'(t)\bigr)\,dt,\\
 Q'(t)&=\int_{\mathbb S^2}
 \bigl[(\partial_t v_n)(v_\tau\cdot H)+v_n(\partial_t v_\tau\cdot H)
                       +v_n(v_\tau\cdot\partial_tH)\bigr]\,d\omega .
\end{align*}
The \(k=3\) case of \eqref{eq:tangential-elliptic} yields
\[
 |C_\phi|+|J_1|+|J_2|\le C\int_r^s|\phi'(t)|
 \left(\|v(t)\|_{3,S}^3+
       \int_{\mathbb S^2}|\partial_t v|\,|v|\,|H|\,d\omega\right)\,dt .
\]
Put \(D_\tau(t)=\|\nabla_{\mathbb S^2}v(t)\|_{2,S}\).
By \eqref{eq:spherical-gn} and \eqref{eq:tangential-embeddings},
\begin{align*}
 \|v(t)\|_{3,S}^3
 &\le C\bigl(V(t)^p g(t)^{(3-p)/2}+V(t)^3\bigr),\\
 \|v(t)\|_{4,S}\|H(t)\|_{4,S}
 &\le C\|v(t)\|_{4,S}\|v(t)\|_{4/3,S}
 \le C V(t)^p(D_\tau(t)+V(t))^{2-p},\\
 \int_{\mathbb S^2}|\partial_t v|\,|v|\,|H|\,d\omega
 &\le\|\partial_t v(t)\|_{2,S}\|v(t)\|_{4,S}\|H(t)\|_{4,S}\\
 &\le C\bigl(V(t)^p g(t)^{(3-p)/2}+V(t)^2 g(t)^{1/2}\bigr).
\end{align*}
For \(0<\gamma<1\), \(\int_{G_h}g^\gamma\le C d^{1-\gamma}F^\gamma\).
Since \(p>1\), \((3-p)/2<1\), so \(V\le L_*\) on \(G_h\) gives
\[
 |C_\phi|+|C_w|
 \le C_\varepsilon d^{-N}
       \bigl(A^p F^{(3-p)/2}+A^2F^{1/2}+A^3\bigr).
\]

\emph{Drift.}
Subtracting the mean \(\overline v_{B_s}\) and applying Poincar\'e's
and H\"older's inequalities gives
\[
 W\le\|v-\overline v_{B_s}\|_{L^2(B_s)}
       + |B_s|^{1/2}|\overline v_{B_s}|
 \le C(F^{1/2}+A).
\]
Hence \eqref{eq:drift-v} and \eqref{eq:tangent-w-l2} give
\[
 |D_\phi|\le C d^{-1}W^2,\qquad
 |D_w|\le \|x\cdot\nabla v+v\|_{L^2(B_s)}\|w\|_{L^2(B_s)}
 \le C_\varepsilon d^{-N}(AF^{1/2}+A^2).
\]
Substitution in \eqref{eq:local-energy-test} proves \eqref{eq:tangential}.
\end{proof}

\section{Sublinear growth of the Dirichlet integral}\label{sec:growth}

Throughout this section, let \((U,P)\) be a weak solution of
\eqref{eq:leray} with \(U\in\Morrey^{q,1}(\R^3)\) and \(1<q\le3/2\).
Suppose that for some \(1<p<6/5\), \(K>0\), and \(\sigma\ge0\),
\begin{equation}\label{eq:lp-growth}
\int_{B_R}|U|^p\le K R^\sigma\qquad (R\ge1).
\end{equation}
Define
\begin{equation}\label{eq:scale-parameters}
\mu=1+\frac{\sigma-3}{p},\qquad
\nu=2+\frac{2q}{3},\qquad
\theta=\frac{2-p}{\nu-p}\in(0,1).
\end{equation}
For \(R\ge1\), define the rescaled velocity, pressure, and drift coefficient by
\[
v(x)=R U(Rx),\qquad \pi(x)=R^2 P(Rx),\qquad b=aR^2.
\]
Differentiating the rescaled fields gives
\[
\begin{aligned}
\Delta v(x)&=R^3\Delta U(Rx),&
 (v\cdot\nabla)v(x)&=R^3((U\cdot\nabla)U)(Rx),\\
b(x\cdot\nabla v+v)(x)
 &=aR^3((y\cdot\nabla)U+U)(Rx),&
\nabla\pi(x)&=R^3\nabla P(Rx).
\end{aligned}
\]
Thus \((v,\pi)\) solves \eqref{eq:scaled}. For \(1\le r<s\le2\) and
\(\delta\ge\sigma\), put
\[
d=s-r,\qquad e_R(z)=R^{-\delta}E(Rz),\qquad Y=1+e_R(s).
\]
The quantities defined in Section~\ref{sec:local} satisfy
\begin{equation}\label{eq:scaling}
\begin{aligned}
F(z)&=R E(Rz)=R^{1+\delta}e_R(z),\\
A^p&=R^{p-3}\int_{B_{Rs}}|U|^p
       \le C R^{p-3+\sigma}=C R^{p\mu},\\
W^2&=R^{-1}\int_{B_{Rs}}|U|^2.
\end{aligned}
\end{equation}
Since \(Rs\ge1\) and \(1-6/q<0\), the Morrey--Sobolev estimate
\eqref{eq:ms} gives
\[
\int_{B_{Rs}}|U|^\nu\le C(1+E(Rs))\le C R^\delta Y .
\]
Since \(2=p(1-\theta)+\nu\theta\), H\"older's inequality gives
\begin{equation}\label{eq:quadratic}
\begin{aligned}
\int_{B_{Rs}}|U|^2
&\le \left(\int_{B_{Rs}}|U|^p\right)^{1-\theta}
     \left(\int_{B_{Rs}}|U|^\nu\right)^\theta\\
&\le C R^{\sigma(1-\theta)+\delta\theta}Y^\theta
\le C R^\delta Y^\theta,\\
\frac{(1+b)W^2}{R^{1+\delta}}
&=\frac{R^{-2}+a}{R^\delta}\int_{B_{Rs}}|U|^2
\le C Y^\theta.
\end{aligned}
\end{equation}

\begin{proposition}\label{prop:sublinear}
Suppose that \eqref{eq:lp-growth} holds with \(\sigma<1\).
If \(\mu<-1\), or if \(q=3/2\) and \(\mu=-1\), then
\(E(R)=O(R^\delta)\) for some \(0\le\delta<1\).
\end{proposition}

\begin{proof}
\textit{Case \(\mu<-1\).} Set \(\delta=\max\{\sigma,3+2\mu\}<1\).
Divide \eqref{eq:tangential} by \(R^{1+\delta}\).
Estimate \((1+b)W^2\) by \eqref{eq:quadratic}.
Since \(R\ge1\), \(Y\ge1\), \(\mu<-1\), and \(\delta\ge0\),
\eqref{eq:scaling} and \(b=aR^2\) give
\begin{align*}
&R^{-1-\delta}\bigl(A^2+A^pF^{(2-p)/2}+A^pF^{(3-p)/2}
       +A^2F^{1/2}+A^3+bA^2\bigr)\\
&\qquad\le C Y^{(3-p)/2}.
\end{align*}
Moreover, since \(\delta\ge3+2\mu\),
\[
R^{-1-\delta}bAF^{1/2}
\le C R^{(3+2\mu-\delta)/2}Y^{1/2}\le C Y^{1/2}.
\]
Combining these bounds, we obtain
\begin{equation}\label{eq:iteration-use}
e_R(r)\le \varepsilon e_R(s)+C_\varepsilon d^{-N}
\bigl(1+e_R(s)^\beta\bigr).
\end{equation}
We may take \(\beta=\max\{\theta,(3-p)/2\}<1\).

\textit{Case \(q=3/2\), \(\mu=-1\).} Set \(\delta=\sigma<1\).
Here \(\nu=3\), so
\[
\|v\|_{L^3(B_s)}^2=\|U\|_{L^3(B_{Rs})}^2
\le C R^{2\delta/3}Y^{2/3}.
\]
The additional terms in \eqref{eq:mixed} satisfy
\begin{align*}
R^{-1-\delta}\|v\|_{L^3(B_s)}^2 A^{p/3}F^{(3-p)/6}
&\le C
 R^{-1-\delta+2\delta/3-p/3+(1+\delta)(3-p)/6}
 Y^{2/3+(3-p)/6}\\
&=C R^{-(1+p)/2+(1-p)\delta/6}Y^{(7-p)/6}
\le C Y^{(7-p)/6},\\
R^{-1-\delta}\|v\|_{L^3(B_s)}^2 A
&\le C R^{-2-\delta/3}Y^{2/3}\le C Y^{2/3}.
\end{align*}
Also, by \eqref{eq:scaling} with \(\mu=-1\),
\begin{align*}
R^{-1-\delta}\bigl(A^pF^{(3-p)/2}+A^3\bigr)
&\le C\bigl(R^{-p-(p-1)(1+\delta)/2}Y^{(3-p)/2}
             +R^{-4-\delta}\bigr)\\
&\le C Y^{(3-p)/2}.
\end{align*}
Combining these bounds with \eqref{eq:quadratic} in \eqref{eq:mixed}
gives \eqref{eq:iteration-use} with
\(\beta=\max\{\theta,(3-p)/2,(7-p)/6\}<1\).

For each fixed \(R\), \(e_R\) is bounded on \([1,2]\) by local
regularity, and the constants in \eqref{eq:iteration-use} are
independent of \(R\). Lemma~\ref{lem:iterate} therefore gives
\[
e_R(1)\le C\quad (R\ge1),\qquad
E(R)=R^\delta e_R(1)\le C R^\delta.
\]
\end{proof}

\begin{proof}[Proof of Theorem~\ref{thm:main}\textup{(i)}]
Choose \(1<p<\min\{\ell,6/5\}\).
For \(M_\ell=\|U\|_{\Morrey^{q,\ell}}\) and \(B=B_R(x)\),
H\"older's inequality gives
\begin{align*}
\int_B|U|^p
&\le |B|^{1-p/\ell}
       \left(\int_B|U|^\ell\right)^{p/\ell}\\
&\le C M_\ell^p R^{3(1-p/\ell)}R^{(3-3\ell/q)p/\ell}
= C M_\ell^p R^{3-3p/q}.
\end{align*}
Taking \(p=1\) in the ball estimate also gives \(U\in\Morrey^{q,1}\).
For the chosen \(p>1\), the exponents in \eqref{eq:scale-parameters} satisfy
\[
\sigma=3-3p/q\le3-2p<1,\qquad
\mu=1-3/q,\qquad
\begin{cases}
\mu<-1,&q<3/2,\\
\mu=-1,&q=3/2.
\end{cases}
\]
Proposition~\ref{prop:sublinear} gives sublinear Dirichlet growth.
The criterion \eqref{eq:cwcriteria} and the profile equation then give
\[
E(R)=O(R^\delta),\quad \delta<1
\quad\Longrightarrow\quad U=0
\quad\Longrightarrow\quad \nabla P=0.
\]
\end{proof}

\section{Outer exponents above \texorpdfstring{\(3/2\)}{3/2}}\label{sec:upper}

\begin{proof}[Proof of Theorem~\ref{thm:main}\textup{(ii)}]
For \(1\le\ell\le q\), H\"older's inequality on \(B=B_R(x)\) gives
\[
 R^{3/q-3}\int_B |U|
 \le |B_1|^{1-1/\ell} R^{3/q-3/\ell}
       \|U\|_{L^\ell(B)} .
\]
Taking the supremum over all balls yields \(M:=\|U\|_{\Morrey^{q,1}}\le
|B_1|^{1-1/\ell}\|U\|_{\Morrey^{q,\ell}}\).
If \(3/2<q<6\), the theorem of Wang, Jiu, and Wei
\cite[Theorem~1.2]{WangJiuWei} gives \(U=0\),
and \eqref{eq:leray} gives \(\nabla P=0\).

Now assume \(6\le q<\infty\) and \(M>0\), and set \(p_q=6q/(2q-3)\).
Wang, Jiu, and Wei \cite[Section~4.2]{WangJiuWei} bound the local Morrey
norm by its global counterpart and integrate the \(p_q\)-th power of the
resulting bound up to \(T\). Scaling gives
\begin{align*}
 \|u(t)\|_{\Morrey^{q,1}}&=\lambda(t)^{1-3/q}M,\\
 \int_{T-\eta}^{T}\|u(t)\|_{\Morrey^{q,1}}^{p_q}\,dt
 &= C_{a,q}M^{p_q}\int_0^\eta \tau^{-3(q-3)/(2q-3)}\,d\tau
 \qquad(\eta>0).
\end{align*}
The exponent of \(\tau\) is \(-1\) at \(q=6\) and is less than \(-1\)
for \(q>6\). We apply the local estimate on cylinders ending at the
time \(t_0<T\) for which \(u(\cdot,t_0)=U\).

Write \(Q_R=B_R\times(-R^2,0)\). For \(y_0\in\R^3\) and \(r>0\), set
\[
 t_0=T-\frac1{2a},\qquad t_s=t_0+r^2s,\qquad
 v(z,s)=r\,u(y_0+rz,t_s).
\]
The rescaled field \(v\) is a smooth Navier--Stokes solution on \(Q_4\).
For \(-16<s<0\), let \(k=r\lambda(t_s)\). Since
\(\lambda(t_s)\le\lambda(t_0)=1\), we have \(k\le r\). Translation
and dilation in \eqref{eq:morrey} give
\begin{align*}
 v(z,s)&=k\,U\bigl(\lambda(t_s)y_0+kz\bigr),\\
 \|v(\cdot,s)\|_{\Morrey^{q,1}(\R^3)}
 &=k^{1-3/q}M\le r^{1-3/q}M=:\delta_r .
\end{align*}
For \(f\in\Morrey^{q,1}(\R^3)\), the local Morrey norm on \(B_4\) satisfies
\[
 \|f\|_{\Morrey^{q,1}(B_4)}
 :=\sup_{\substack{x\in B_4\\ \rho>0}}
       \rho^{3/q-3}\int_{B_\rho(x)\cap B_4}|f(z)|\,dz
 \le \|f\|_{\Morrey^{q,1}(\R^3)} .
\]
Applying this bound to \(v(\cdot,s)\) and using \eqref{eq:morrey} on
\(B_2\) gives, uniformly in \(y_0\),
\begin{align}
 X_r&:=\|v\|_{L^{p_q}(-16,0;\Morrey^{q,1}(B_4))}
           \le 16^{1/p_q}\delta_r, \label{eq:upper-local-morrey}\\
 \sup_{-4<s<0}\|v(s)\|_{L^1(B_2)}
     &\le 2^{3-3/q}\delta_r . \label{eq:upper-local-mass}
\end{align}
Since \(t_0<T\), the rescaled solution is smooth on a neighborhood of
\(\overline{Q_4}\) and satisfies the local energy identity there.
For each ball \(B\Subset B_4\), let \(\mathcal W_B\) denote the Stokes
pressure projection on \(B\), and set
\[
 h=-\mathcal W_B(v),\qquad w=v+h,\qquad
 \nabla\pi_B=\mathcal W_B\bigl(\Delta v-(v\cdot\nabla)v\bigr).
\]
The field \(h\) is a harmonic gradient. Applying \(I-\mathcal W_B\) to
the momentum equation gives
\[
 \partial_s w-\Delta w+(v\cdot\nabla)w+\nabla\pi_B=(v\cdot\nabla)h .
\]
Testing with \(2w\eta\) for a smooth interior cutoff \(\eta\) gives
the projected local energy identity, as in
\cite[Appendix~A, Lemma~A.2]{ChaeWolfDSS}.
The proof of \cite[Proposition~4.1]{WangJiuWei} uses this identity on
interior balls and estimates on nested cylinders. It therefore applies
on \(Q_4\) with constants independent of \(y_0\). Together with
\eqref{eq:upper-local-morrey}, it yields
\begin{equation}\label{eq:upper-caccioppoli}
 \|v\|_{L^3(-4,0;L^{18/5}(B_2))}^{2}
 \le C_q(X_r^2+X_r^{p_q}+X_r^3)
 \le C_q(\delta_r^2+\delta_r^{p_q}+\delta_r^3).
\end{equation}
These time and space exponents satisfy
\[
 \frac{2}{3}+\frac{3}{18/5}=\frac32<2.
\]
Let \(\varepsilon_*>0\) be the threshold for these exponents in
\cite[Theorem~1.3]{Kwon}. Since \(1-3/q>0\), choose \(r>0\) so that
the right-hand side of \eqref{eq:upper-caccioppoli} is at most
\(\varepsilon_*^2\). This choice works for every \(y_0\).
The local \(L^1\) bound \eqref{eq:upper-local-mass} controls the harmonic
part of the velocity in Kwon's estimate. Hence
\[
 \|v\|_{L^\infty(Q_{1/2})}
 \le C\bigl(1+\|v\|_{L^\infty(-1/4,0;L^1(B_2))}\bigr)
 \le C_q(1+\delta_r).
\]
By continuity up to \(s=0\), the same bound holds for
\(v(0,0)=rU(y_0)\). Taking the supremum over \(y_0\) gives
\[
 \|U\|_{L^\infty(\R^3)}
 =\sup_{y_0\in\R^3}|u(y_0,t_0)|
 \le \frac{C_q(1+\delta_r)}{r}<\infty .
\]
Tsai's bounded-profile theorem \cite[Theorem~1]{Tsai} gives \(U\equiv b\)
for some \(b\in\R^3\). For every \(R>0\),
\[
 |B_1|\,|b|R^{3/q}=R^{3/q-3}\int_{B_R}|b|\,dy\le M .
\]
Sending \(R\to\infty\) gives \(b=0\), and \eqref{eq:leray} gives
\(\nabla P=0\).
\end{proof}

If we extend \eqref{eq:morrey} to \(q=\infty\) and \(\ell=1\) by
setting \(1/q=0\), the Lebesgue differentiation theorem gives
\[
 \|U\|_{\Morrey^{\infty,1}(\R^3)}=|B_1|\,\|U\|_{L^\infty(\R^3)}.
\]
Every \(b\in\R^3\) yields a solution \(U(y)=b\), \(P(y)=-a\,b\cdot y+C\).

\section{Inner exponent one for \texorpdfstring{\(1\le q\le3/2\)}{1<=q<=3/2}}\label{sec:inner}

We first reduce the growth hypothesis in Theorem~\ref{thm:inner} to a
polynomial bound on \(E\). If \(M=\|U\|_{\Morrey^{q,1}}=0\), then
\(U\equiv0\) and \(\nabla P=0\) by \eqref{eq:leray}; hence we may
assume \(M>0\). A common dyadic argument then reduces the energy growth to
\(E(R)=O(R^{3-3/q})\). The sublinear-energy criterion applies for
\(1\le q<3/2\), while at \(q=3/2\) we reconstruct the pressure and
establish the local energy condition in physical variables.

\subsection{Quantitative growth bound at the inner endpoint}

Throughout this section assume \(1\le q\le3/2\),
\(M=\|U\|_{\Morrey^{q,1}}>0\), and write
\[
\sigma_1=3-3/q\in[0,1],\qquad \nu=2+2q/3,\qquad
\theta=\frac1{\nu-1}\in[1/2,3/5],\qquad
I_k(s)=\int_{B_s}|U|^k\,dy.
\]
By \eqref{eq:morrey}, \eqref{eq:ms}, and H\"older's inequality,
\begin{equation}\label{eq:endpoint-I2}
\begin{aligned}
 I_1(s)&\le M s^{\sigma_1},\qquad
 I_\nu(s)\le C_{q,M}(1+E(s)),\\
 I_2(s)&\le I_1(s)^{1-\theta}I_\nu(s)^\theta
 \le C_{q,M}s^{\sigma_1(1-\theta)}(1+E(s))^\theta,
 \qquad s\ge1.
\end{aligned}
\end{equation}

\begin{lemma}[Local pressure estimates]\label{lem:local-pressure}
Let \(s\ge1\) and \(\mathcal E_s=E(s)+s^{-2}I_2(s)\). There exist a
local pressure \(P_{\rm loc}\) and a constant \(c_s\), with
\(P_{\rm har}=P-P_{\rm loc}\) harmonic on \(B_s\), such that
for every \(0<h\le s\),
\begin{equation}\label{eq:endpoint-trace}
 \int_0^s\sup_{\partial B_t}|P_{\rm loc}|\,dt\le C\mathcal E_s,
\end{equation}
\begin{equation}\label{eq:endpoint-harmonic}
 \sup_{B_{s-h/4}}|P_{\rm har}-c_s|
 \le Ch^{-1}\mathcal E_s
 +Ch^{-3/2}\bigl(E(s)^{1/2}+as I_2(s)^{1/2}\bigr).
\end{equation}
The constants are universal.
\end{lemma}

\begin{proof}
Put \(\mathcal E_s=E(s)+s^{-2}I_2(s)\).
By the Sobolev extension theorem on the ball, scaling and a cutoff,
there is a compactly supported field \(V\in W^{1,2}(\R^3)\), equal to
\(U\) on \(B_s\) and supported in \(B_{2s}\), such that
\[
 \|\nabla V\|_{L^2(\R^3)}^2\le C\mathcal E_s.
\]
Set \(A_s=B_{2s}\setminus\overline{B_s}\). Then \(\operatorname{div}V\)
vanishes almost everywhere outside \(A_s\) and has mean zero on \(A_s\).
The Bogovski\u{\i} operator on \(A_s\), whose estimate is uniform under
scaling, supplies a zero-trace correction \(w\) with
\(\operatorname{div}w=\operatorname{div}V\) and
\(\|\nabla w\|_2\le C\|\operatorname{div}V\|_2\).
Extending \(w\) by zero and setting \(\widetilde U=V-w\), we obtain
\[
 \widetilde U=U\quad\text{on }B_s,\qquad
 \operatorname{div}\widetilde U=0,\qquad
 \|\nabla\widetilde U\|_{L^2(\R^3)}^2\le C\mathcal E_s.
\]
Define the local pressure by
\[
 P_{\rm loc}=\sum_{i,j=1}^3 R_iR_j(\widetilde U_i\widetilde U_j),
 \qquad P_{\rm har}=P-P_{\rm loc},
\]
where \(R_i=\partial_i(-\Delta)^{-1/2}\) are the Riesz transforms.
Taking the divergence of \eqref{eq:leray} gives
\(-\Delta P=\sum_{i,j}\partial_i\partial_j(U_iU_j)\), so
\(P_{\rm har}\) is harmonic in \(B_s\).
Sobolev and Calder\'on--Zygmund estimates give
\[
 \|P_{\rm loc}\|_{L^3(\R^3)}
 +\|\nabla P_{\rm loc}\|_{L^{3/2}(\R^3)}\le C\mathcal E_s.
\]
The div--curl theorem of Coifman, Lions, Meyer, and Semmes \cite{CLMS}
applied to \(\partial_j\widetilde U\cdot\nabla\widetilde U_j\)
gives \(\|-\Delta P_{\rm loc}\|_{\mathcal H^1}\le C\mathcal E_s\).
The div--curl estimate can first be applied to smooth divergence-free
convolution approximations of \(\widetilde U\). Their gradients converge
in \(L^2\); the bilinear div--curl bound gives convergence of the products
in \(\mathcal H^1\). This justifies the estimate for the Sobolev extension.
By the real Hardy-space Riesz transform estimate,
\(\|\nabla^2P_{\rm loc}\|_{L^1(\R^3)}\le C\mathcal E_s\).
To prove \eqref{eq:endpoint-trace}, note that for \(f\in C_c^\infty(\R^3)\), the endpoint embedding
\(W^{2,1}(\mathbb S^2)\hookrightarrow L^\infty(\mathbb S^2)\),
obtained by integrating a mixed derivative in local charts, gives
\[
 \int_0^\infty\sup_{\partial B_t}|f|\,dt
 \le C\int_{\R^3}\left(|\nabla^2 f|+\frac{|\nabla f|}{|y|}
                       +\frac{|f|}{|y|^2}\right)dy
 \le C\|\nabla^2 f\|_{L^1(\R^3)}.
\]
The last bound follows by integration by parts against \(y/|y|\) and
\(y/|y|^2\). Apply this inequality to smooth approximations of
\(P_{\rm loc}\) with cutoffs at infinity; the terms with cutoff
derivatives are bounded by the \(L^3\) and \(L^{3/2}\) tails of
\(P_{\rm loc}\) and \(\nabla P_{\rm loc}\), respectively, and tend to
zero. Fatou's lemma yields \eqref{eq:endpoint-trace}, using that
\(P_{\rm loc}\) is smooth inside \(B_s\) by its Poisson equation.

For clarity, we estimate the harmonic remainder without assuming any
pressure normalization at infinity. For smooth mean-zero \(g\) on
\(B_s\), use a single Bogovski\u{\i} operator \(\mathcal B_{B_s}\),
bounded at both exponents \(2\) and \(3/2\), and test with
\(\mathcal B_{B_s}g\) in
\eqref{eq:leray}. Integration by parts, including the drift term,
gives a decomposition \(P-c_s=P_{\rm lin}+P_{\rm quad}\) on \(B_s\),
with
\begin{equation}\label{eq:pressure-dual}
\begin{aligned}
 \|P_{\rm lin}\|_{L^2(B_s)}
 &\le C\bigl(E(s)^{1/2}+as I_2(s)^{1/2}\bigr),\\
 \|P_{\rm quad}\|_{L^3(B_s)}
 &\le C\|U\|_{L^6(B_s)}^2\le C\mathcal E_s.
\end{aligned}
\end{equation}
To justify the decomposition, we observe that the viscous and drift terms
together define a bounded linear functional on \(L^2_0(B_s)\). Its norm
is bounded by the first right-hand side in \eqref{eq:pressure-dual} because
\(\|\nabla\mathcal B_{B_s}g\|_2+s^{-1}\|\mathcal B_{B_s}g\|_2
\le C\|g\|_2\). The convection term defines a bounded functional on
\(L^{3/2}_0(B_s)\), using the corresponding Bogovski\u{\i} estimate
and \(U\otimes U\in L^3(B_s)\). Duality gives the two summands in
\eqref{eq:pressure-dual}; the equation identifies their sum with
\(P\) modulo a constant. The final bound follows by the Sobolev
inequality for \(\widetilde U\).
For \(0<h\le s\) and \(|y|\le s-h/4\), average the harmonic function
\(P_{\rm har}-c_s\) over \(B_{h/8}(y)\subset B_s\). Using
\eqref{eq:pressure-dual} and the \(L^3\) bound for \(P_{\rm loc}\),
we obtain \eqref{eq:endpoint-harmonic}. All constants are universal,
with the explicit factor \(a\) retained.

\end{proof}

\begin{lemma}[Thin-annulus absorption]\label{lem:thin-annulus}
There exists a universal \(\varepsilon_0>0\) with the following
property. Let \(\kappa\ge1\), \(R\ge1\), \(R\le r<s\le2R\),
\((\kappa R)^{-1}\le h=s-r\le R\), and
\(m=\int_{B_s\setminus\overline B_r}|U|\,dy\).
If \(m\le\varepsilon_0 h^2\), then
\begin{equation}\label{eq:thin-absorption}
 E(r)\le\tfrac12 E(s)+C_{a,q,M,\kappa}R^5.
\end{equation}
\end{lemma}

\begin{proof}
Use the pressure decomposition of Lemma~\ref{lem:local-pressure} on \(B_s\).
Put \(\mathcal E_s=E(s)+s^{-2}I_2(s)\).
\textit{Choice of cutoff and energy estimate.}
By coarea and Chebyshev's inequality, there is a measurable set
\(G\subset(r+h/4,s-h/4)\) with \(|G|\ge h/4\) such that
\[
 M(t):=\int_{\partial B_t}|U|\,dS\le 4m/h\qquad(t\in G).
\]
Take the radial Lipschitz cutoff \(\phi(t)=1-|G\cap(r,t)|/|G|\)
for \(r\le t\le s\), extended by one and zero on the two sides.
Thus \(|\phi'|\le4h^{-1}\mathbf1_G\).
Testing with \(\phi U\) is justified by approximation of this compactly
supported Lipschitz cutoff. On a sphere \(\partial B_t\), apply the
Gagliardo--Nirenberg inequality \eqref{eq:spherical-gn} at \(p=1,k=3\)
(or its local-chart version) and rescale. This gives
\[
 \int_{\partial B_t}|U|^3\,dS
 \le C\bigl(M(t)E'(t)+t^{-4}M(t)^3\bigr).
\]
Consequently,
\begin{equation}\label{eq:endpoint-cubic}
 \int_{B_s}|U|^3|\nabla\phi|\,dy
 \le C\frac m{h^2}E(s)+CR^{-4}(m/h)^3.
\end{equation}
The pressure term is unchanged by subtracting \(c_s\), because
\(\operatorname{div}U=0\). By \eqref{eq:endpoint-trace}, coarea,
and \eqref{eq:endpoint-harmonic},
\begin{equation}\label{eq:endpoint-pressure-flux}
\begin{aligned}
 \left|\int_{B_s} P U\cdot\nabla\phi\,dy\right|
 &\le C\frac m{h^2}\mathcal E_s\\
 &\quad+C\frac m{h^{5/2}}\bigl(E(s)^{1/2}+as I_2(s)^{1/2}\bigr).
\end{aligned}
\end{equation}
For the local pressure we used the bound on \(M(t)\) on \(G\)
and integrated the supremum of \(|P_{\rm loc}|\) in \(t\); for the
harmonic part we used \(\int_{B_s}|U||\nabla\phi|\,dy\le4m/h\).
The viscous error is bounded by \(\varepsilon E(s)+C_\varepsilon h^{-2}I_2(s)\),
and integration by parts gives
\[
 a\int_{B_s}(y\cdot\nabla U+U)\cdot\phi U\,dy
 =-\frac a2\int_{B_s}(\phi+y\cdot\nabla\phi)|U|^2\,dy.
\]
Combining the estimates in the tested equation yields, without any
smallness assumption on \(m\),
\begin{equation}\label{eq:basic-annulus}
\begin{aligned}
 E(r)\le{}&\left(\varepsilon+C\frac m{h^2}\right)E(s)
 +C\left(C_\varepsilon h^{-2}+a(1+R/h)+\frac m{h^2}s^{-2}\right)I_2(s)\\
 &+CR^{-4}(m/h)^3
 +C\frac m{h^{5/2}}\bigl(E(s)^{1/2}+as I_2(s)^{1/2}\bigr).
\end{aligned}
\end{equation}
Choose \(\varepsilon=1/8\), and then a universal \(\varepsilon_0\le1\)
so that \(Cm/h^2\le1/8\) whenever \(m\le\varepsilon_0 h^2\).
As \(h\ge(\kappa R)^{-1}\), the remaining terms are bounded by
\[
 C_{a,q,M,\kappa}\left[R^{2+\sigma_1(1-\theta)}(1+E(s))^\theta
 +R^{1/2}E(s)^{1/2}
 +R^{3/2+\sigma_1(1-\theta)/2}(1+E(s))^{\theta/2}+1\right].
\]
Here we used \eqref{eq:endpoint-I2}, \(m/h\le h\le R\), and
\(m/h^{5/2}\le h^{-1/2}\). Since \(\theta=3/(3+2q)\),
\[
 \frac{2+\sigma_1(1-\theta)}{1-\theta}
 =\frac{2}{1-\theta}+\sigma_1=5,\qquad
 \frac{3/2+\sigma_1(1-\theta)/2}{1-\theta/2}\le\frac{5}{2}.
\]
Young's inequality therefore bounds the expression by
\(E(s)/4+C_{a,q,M,\kappa}R^5\). This proves \eqref{eq:thin-absorption}.
\end{proof}

\begin{lemma}[Growth reduction]\label{lem:growth-reduction}
For \(1<q\le3/2\), there exists a universal \(c>0\) such that, for all
sufficiently large \(R\),
\begin{equation}\label{eq:endpoint-feedback}
 E(R)\le C_{a,q,M}R^5+\exp(-cR^{3/q-1}/M)E(2R).
\end{equation}
For \(q=1\) and each fixed \(\kappa\ge1\), for all sufficiently large
\(R\) (depending also on the \(L^1\) tail of \(U\)),
\begin{equation}\label{eq:lone-feedback}
 E(R)\le C_{a,M,\kappa}R^5+\exp(-c\kappa R^2)E(2R),
\end{equation}
with the same universal \(c\), decreased if necessary.
Each of the following conditions implies \(E(R)=O(R^5)\).
\begin{align*}
&1<q\le3/2,\qquad
\liminf_{R\to\infty}R^{1-3/q}\log(2+E(R))<c_*/M,
\quad c_*=c/8,\\
&q=1,\qquad
\liminf_{R\to\infty}R^{-2}\log(2+E(R))<\infty.
\end{align*}
\end{lemma}

\begin{proof}
Set \(\Gamma=2-\sigma_1=3/q-1\in[1,2]\). Fix a universal
\(0<c_1\le\min\{1,\varepsilon_0/4\}\) and set
\[
 n=\begin{cases}
 \lfloor c_1R^\Gamma/M\rfloor,&1<q\le3/2,\\
 \lfloor c_1\kappa R^2\rfloor,&q=1,
 \end{cases}
 \qquad h=R/n,\qquad r_j=R+jh\quad(0\le j\le n).
\]
For \(q>1\), \(\Gamma<2\), so \(R^{-1}\le h\le R\) for large \(R\).
For \(q=1\), \((\kappa R)^{-1}\le h\le R\) for large \(R\).
Write
\[
 m_R=\int_{B_{2R}\setminus B_R}|U|,\qquad
 m_j=\int_{B_{r_{j+1}}\setminus B_{r_j}}|U|.
\]
The number of bad annuli, for which \(m_j>\varepsilon_0h^2\), is at most
\[
 \frac{m_R}{\varepsilon_0h^2}
 =\frac{m_R n}{\varepsilon_0R^2}\,n.
\]
When \(q>1\), \(m_R\le2MR^{\sigma_1}\), and this number is bounded by
\(2c_1n/\varepsilon_0\le n/2\). When \(q=1\), \(m_R\to0\) because
\(U\in L^1\), so for every fixed \(\kappa\) the number is bounded by
\(c_1\kappa m_R n/\varepsilon_0\le n/2\) for large \(R\).
Apply Lemma~\ref{lem:thin-annulus} on the good annuli and monotonicity of
\(E\) on the bad ones. Iterating from \(2R\) down to \(R\) gives
\[
 E(R)\le2C_{a,q,M,\kappa}R^5+2^{-n/2}E(2R),
\]
where \(\kappa=1\) if \(q>1\). Since \(n\) is at least half the
quantity inside the floor for large \(R\), both
\eqref{eq:endpoint-feedback} and \eqref{eq:lone-feedback} follow with
\(c=c_1\log2/4\).

Suppose first \(q>1\) and the stated strict liminf bound holds. There
exist \(S_j\to\infty\) with \(E(S_j)\le\exp(cS_j^\Gamma/(8M))\).
Since \(2^\Gamma\le4\), \eqref{eq:endpoint-feedback} at \(R=S_j/2\)
gives
\[
 E(S_j/2)\le C_{a,q,M}(S_j/2)^5+\exp(-cS_j^\Gamma/(8M)).
\]
If \(q=1\), the finite liminf gives \(A>0\) and \(S_j\to\infty\) with
\(E(S_j)\le\exp(AS_j^2)\). Choose a fixed \(\kappa\ge1\) such that
\(c\kappa/4>A+1\). Then \eqref{eq:lone-feedback} gives
\[
 E(S_j/2)\le C_{a,M,\kappa}(S_j/2)^5+\exp(-S_j^2).
\]
In either case we have, for some \(C,d>0\) and all large \(R\),
\[
 E(R)\le CR^5+e^{-dR^\Gamma}E(2R),\qquad E(S_j/2)\le C_0(S_j/2)^5,
\]
where \(C_0\) may be enlarged to satisfy \(C_0\ge2C\).
Fix \(R_1\) so large that \(2^5e^{-dR^\Gamma}\le1/2\) for
\(R\ge R_1\) and the estimates hold there. Then
\[
 E(2R)\le C_0(2R)^5\quad\Longrightarrow\quad E(R)\le C_0R^5
 \qquad(R\ge R_1).
\]
Iterate downwards along the dyadic subdivisions of \(S_j/2\). For each
\(r\ge R_1\), choose \(j\) large enough that one such subdivision lies
in \([r,2r]\). Monotonicity yields \(E(r)\le2^5C_0r^5\), as required.
\end{proof}

\subsection{From polynomial growth to sublinear or linear energy growth}

\begin{lemma}[Coarse-scale energy estimate]\label{lem:coarse-energy}
For \(1\le q\le3/2\) and every \(0<\eta<1\), there exist constants
\(C_\eta,R_\eta>0\) such that
\begin{equation}\label{eq:dyadic}
 E(R)\le\eta E(2R)+C_\eta R^{\sigma_1},\qquad R\ge R_\eta.
\end{equation}
In particular, if \(E(R)=O(R^N)\) for some finite \(N\ge0\), then
\begin{equation}\label{eq:energy-sharp-poly}
 E(R)\le CR^{\sigma_1},\qquad R\ge1.
\end{equation}
\end{lemma}

\begin{proof}
Take \(r=R\), \(s=2R\), \(h=R\) in \eqref{eq:basic-annulus}. Then
\(m\le 2MR^{\sigma_1}\), and \(0\le\sigma_1\le1\) gives
\[
\begin{aligned}
 m/h^2&\le2MR^{\sigma_1-2}\to0,\\
 R^{-4}(m/h)^3&\le CM^3R^{3\sigma_1-7}\le CM^3,\\
 m/h^{5/2}&\le2MR^{\sigma_1-5/2}\le 2M,\\
 as\,m/h^{5/2}&\le CaMR^{\sigma_1-3/2}\le CaM.
\end{aligned}
\]
Hence, with \(\varepsilon>0\) chosen sufficiently small and \(R\)
sufficiently large, \eqref{eq:basic-annulus} and Young's inequality give
\[
 E(R)\le\tfrac\eta2 E(2R)+C_{\eta,a,M}\bigl(1+I_2(2R)\bigr).
\]
By \eqref{eq:endpoint-I2},
\[
 C_{\eta,a,M}I_2(2R)
 \le C_{\eta,a,q,M}R^{\sigma_1(1-\theta)}(1+E(2R))^\theta
 \le \tfrac\eta2 E(2R)+C_{\eta,a,q,M}R^{\sigma_1}.
\]
This proves \eqref{eq:dyadic}. If \(E(R)\le CR^N\) for \(R\ge1\),
choose \(0<\eta<\min\{2^{-N},2^{-\sigma_1}\}\). Then
\[
 E(R)\le \eta^nE(2^nR)+C_\eta R^{\sigma_1}
          \sum_{j=0}^{n-1}(2^{\sigma_1}\eta)^j
 \le CR^N(2^N\eta)^n+\frac{C_\eta R^{\sigma_1}}{1-2^{\sigma_1}\eta}.
\]
Letting \(n\to\infty\) proves \eqref{eq:energy-sharp-poly} for large
\(R\), and local finiteness gives the bound for \(R\ge1\).
\end{proof}

By Lemmas~\ref{lem:growth-reduction} and~\ref{lem:coarse-energy}, either
hypothesis of Theorem~\ref{thm:inner} implies \eqref{eq:energy-sharp-poly}.
For \(1\le q<3/2\), we have \(\sigma_1<1\), so \eqref{eq:cwcriteria}
gives \(U\equiv0\) and hence \(\nabla P=0\). In particular, at \(q=1\),
\eqref{eq:energy-sharp-poly} gives \(\int_{\R^3}|\nabla U|^2\,dy<\infty\).
Alternatively, the Sobolev inequality together with \(U\in L^1\)
yields \(U\in L^6\cap L^1\subset L^3\), and the classical theorem
\cite{NRS} applies.

\subsection{The endpoint \texorpdfstring{\((q,\ell)=(3/2,1)\)}{(q,l)=(3/2,1)}}\label{sec:corner}

It remains to consider \(q=3/2\). Here \(\sigma_1=1\), \(\nu=3\), and
\eqref{eq:ms}, \eqref{eq:endpoint-I2}, and \eqref{eq:energy-sharp-poly}
give
\begin{equation}\label{eq:bddflux}
 E(R)=O(R),\qquad
 I_1(R)+I_2(R)+I_3(R)\le CR\qquad(R\ge1).
\end{equation}

\paragraph{Pressure reconstruction.}
Let \(R_i\) denote the \(i\)-th Riesz transform on \(\R^3\). For \(L>0\), set
\[
 P_L=\sum_{i,j=1}^3 R_iR_j\bigl(\mathbf1_{B_L} U_iU_j\bigr).
\]
Fix \(R\ge1\) and \(L_2>L_1>2R\). For the kernel \(K_{ij}\) of
\(R_iR_j\) away from the origin, we have
\[
 |x-y|\ge |y|/2 \quad (x\in B_R,\ |y|>L_1),\qquad
 |K_{ij}(x-y)|\le C|y|^{-3}.
\]
Summing over dyadic annuli and applying \eqref{eq:bddflux} gives
\begin{align*}
 \|P_{L_2}-P_{L_1}\|_{L^\infty(B_R)}
 &\le C\int_{|y|>L_1}|U(y)|^2|y|^{-3}\,dy\\
 &\le C\sum_{k=0}^\infty (2^kL_1)^{-3} I_2(2^{k+1}L_1)
 \le C L_1^{-2}\sum_{k=0}^\infty 2^{-2k}.
\end{align*}
It follows that \(P_L\) is Cauchy in \(L^{3/2}(B_R)\) for each \(R\).
Write \(P_0\) for its local limit. The \(L^{3/2}\) boundedness of the
Riesz transforms and the preceding tail estimate give
\[
\begin{aligned}
 \|P_{2R}\|_{L^{3/2}(\R^3)}^{3/2}
 &\le C I_3(2R)\le CR,\\
 \|P_0-P_{2R}\|_{L^{3/2}(B_R)}^{3/2}
 &\le CR^3(R^{-2})^{3/2}\le C.
\end{aligned}
\]
It follows that
\begin{equation}\label{eq:pressure-growth}
 \int_{B_R}|P_0|^{3/2}\le CR\qquad(R\ge1).
\end{equation}
Taking the divergence of \eqref{eq:leray} and using the definition of
\(P_L\), we obtain the distributional identities
\[
\begin{aligned}
 -\Delta P&=\sum_{i,j}\partial_i\partial_j(U_iU_j),\\
 -\Delta P_L&=\sum_{i,j}\partial_i\partial_j
                       (\mathbf1_{B_L}U_iU_j)
 \xrightarrow[L\to\infty]{\mathcal D'}
 \sum_{i,j}\partial_i\partial_j(U_iU_j).
\end{aligned}
\]
Thus \(H=P-P_0\) is harmonic. To identify its gradient, fix \(x_0\in\R^3\)
and take \(\varphi_R(y)=R^{-3}\varphi((y-x_0)/R)\) with
\(\varphi\in C_c^\infty(B_1)\) radial and of integral one.
The mean-value property of \(\partial_i H\) gives
\[
 \partial_iH(x_0)
 =\langle\partial_iP,\varphi_R\rangle
  -\langle\partial_iP_0,\varphi_R\rangle .
\]
Equation \eqref{eq:leray} gives
\[
 \langle\partial_iP,\varphi_R\rangle
 =\int U_i\Delta\varphi_R
  +\sum_j\int U_iU_j\partial_j\varphi_R
  +a\int U_i(2\varphi_R+y\cdot\nabla\varphi_R).
\]
For \(R\ge 1+|x_0|\), \(B_R(x_0)\subset B_{2R}\). Using
\eqref{eq:bddflux} and \eqref{eq:pressure-growth},
\[
\begin{aligned}
 \left|\int U_i\Delta\varphi_R\right|
 &\le C R^{-5} I_1(2R)\le CR^{-4},\\
 \left|\sum_j\int U_iU_j\partial_j\varphi_R\right|
 &\le C R^{-4} I_2(2R)\le CR^{-3},\\
 \left|a\int U_i(2\varphi_R+y\cdot\nabla\varphi_R)\right|
 &\le C a(R^{-3}+2R\,R^{-4})I_1(2R)\le C_aR^{-2},\\
 |\langle\partial_iP_0,\varphi_R\rangle|
 &\le C R^{-4}|B_{2R}|^{1/3}
              \left(\int_{B_{2R}}|P_0|^{3/2}\right)^{2/3}
 \le CR^{-7/3}.
\end{aligned}
\]
Letting \(R\to\infty\) gives \(\nabla H(x_0)=0\) for every \(x_0\).
Hence \(P\) and \(P_0\) differ by a constant.

\paragraph{Local energy in physical variables.}
For \(t<T\), set
\[
\begin{aligned}
u(x,t)&=\lambda(t)U(\lambda(t)x),&
p(x,t)&=\lambda(t)^2P_0(\lambda(t)x),\\
\lambda(t)&=[2a(T-t)]^{-1/2},&
dt&=a^{-1}\lambda^{-3}d\lambda .
\end{aligned}
\]
For any \(\rho>0\), take \(t_0<T\) with \(\rho\lambda(t_0)\ge1\).
Changing variables \(y=\lambda(t)x\) and using \eqref{eq:bddflux}
and \eqref{eq:pressure-growth}, we find for \(t\in[t_0,T)\) that
\[
\begin{aligned}
 \int_{B_\rho}|u(x,t)|^2\,dx
 &=\lambda^{-1}I_2(\rho\lambda)\le C\rho,\\
 \int_{B_\rho}|u(x,t)|^3\,dx
 &=I_3(\rho\lambda)\le C\rho\lambda,\\
 \int_{B_\rho}|p(x,t)|^{3/2}\,dx
 &=\int_{B_{\rho\lambda}}|P_0(y)|^{3/2}\,dy
 \le C\rho\lambda,\\
 \int_{t_0}^T\lambda(t)\,dt
 &=a^{-1}\int_{\lambda(t_0)}^\infty z^{-2}\,dz
 =\frac{1}{a\lambda(t_0)}.
\end{aligned}
\]
Choose \(0\le\zeta\le1\) in \(C_c^\infty(B_\rho)\) with
\(\zeta=1\) on \(B_{\rho/2}\). For \(T_j\uparrow T\), the local energy
identity reads
\begin{align*}
 &\tfrac12\int_{B_\rho}|u(T_j)|^2\zeta
   +\int_{t_0}^{T_j}\int_{B_\rho}|\nabla u|^2\zeta\\
 &\qquad=\tfrac12\int_{B_\rho}|u(t_0)|^2\zeta
   +\int_{t_0}^{T_j}\int_{B_\rho}
      \left[\tfrac12|u|^2\Delta\zeta
        +\bigl(\tfrac12|u|^2+p\bigr)u\cdot\nabla\zeta\right].
\end{align*}
Writing \(Q_\rho=B_\rho\times(t_0,T)\), we have
\[
\begin{aligned}
 \int_{Q_\rho}|p||u|
 &\le \|p\|_{L^{3/2}(Q_\rho)}\|u\|_{L^3(Q_\rho)}<\infty,\\
 \int_{t_0}^{T_j}\int_{B_{\rho/2}}|\nabla u|^2
 &\le C_{\rho,t_0,\zeta}\left(1+\int_{Q_\rho}
                         (|u|^2+|u|^3+|p||u|)\right),\\
 \lim_{j\to\infty}\int_{t_0}^{T_j}\int_{B_{\rho/2}}|\nabla u|^2
 &=\int_{t_0}^{T}\int_{B_{\rho/2}}|\nabla u|^2<\infty.
\end{aligned}
\]
The velocity therefore has bounded kinetic energy and finite total
dissipation on \(B_{\rho/2}\times(t_0,T)\). Smoothness for \(t<T\)
supplies the bounds on any additional compact time interval strictly
below \(T\). Hence the local energy condition holds on cylinders ending
at \(T\), and Tsai's criterion \cite[Theorem~2]{Tsai} gives \(U\equiv0\).
This proves Theorem~\ref{thm:inner}. The same argument with the
quantitative threshold in Lemma~\ref{lem:growth-reduction} gives
\eqref{eq:exp}. Statement~\eqref{eq:lone-necessary} follows by
contraposition from Theorem~\ref{thm:inner}\textup{(ii)}.

\subsection*{Conflict of interest statement}
The authors state that there is no conflict of interest.

\subsection*{Data availability statement}
Data sharing is not applicable to this article as no datasets were generated or analysed for this study.

\subsection*{AI declaration}
The authors acknowledge the use of generative AI tools in developing and checking mathematical arguments and in drafting and revising the
manuscript. The authors take full responsibility for the mathematical content.

\begingroup
\renewcommand{\refname}
\endgroup

\end{document}